\documentclass[final,3p]{elsarticle}

\usepackage{amsmath,amsthm,amssymb,mathrsfs}
\usepackage{enumerate}
\usepackage{slashed}
\usepackage{txfonts,dsfont}
\usepackage{aliascnt}
\usepackage[colorlinks, linkcolor=red, citecolor=green,filecolor=magenta,urlcolor=cyan]{hyperref}

\allowdisplaybreaks

\makeatletter
\newcommand{\autorefcheckize}[1]{%
  \expandafter\let\csname @@\string#1\endcsname#1%
  \expandafter\DeclareRobustCommand\csname relax\string#1\endcsname[1]{%
    \csname @@\string#1\endcsname{##1}\wrtusdrf{##1}}%
  \expandafter\let\expandafter#1\csname relax\string#1\endcsname
}
\makeatother

\allowdisplaybreaks
\newcommand{\R}{\mathbb R}

\newcommand{\ip}[2]{\left\langle #1,#2\right\rangle}

\newcommand{\diver}{\operatorname{div}}

\newcommand{\norm}[1]{\left\lVert#1\right\rVert}
\newcommand{\abs}[1]{\left\lvert#1\right\rvert}
\newcommand{\set}[1]{\left\{#1\right\}}
\newcommand{\kh}[1]{\left(#1\right)}%
\newcommand{\zkh}[1]{\left[#1\right]}%
\newcommand{\dkh}[1]{\left\{#1\right\}}%

\theoremstyle{plain}
\newtheorem{theorem}{Theorem}[section]

\newaliascnt{lem}{theorem}
\newtheorem{lem}[lem]{Lemma}
 \aliascntresetthe{lem}

\newaliascnt{cor}{theorem}
\newtheorem{cor}[cor]{Corollary}
 \aliascntresetthe{cor}

\newaliascnt{prop}{theorem}
\newtheorem{prop}[prop]{Proposition}
 \aliascntresetthe{prop}

\theoremstyle{remark}
\newtheorem{rem}{Remark}[section]

\theoremstyle{definition}

\numberwithin{equation}{section}

\usepackage{esint}
\DeclareMathOperator{\tr}{tr}

\begin{document}

\begin{frontmatter}

\title{A Gap for the First Jacobi Eigenvalue of~Embedded~Minimal~Hypersurfaces~in~Spheres}

\author[swjtu]{Qing Cui\fnref{fund}}
\ead{cuiqing@swjtu.edu.cn}

\author[swjtu]{Shichao Wang}
\ead{kpkbpple@gmail.com}

\address[swjtu]{School of Mathematics, Southwest Jiaotong University,
611756 Chengdu, Sichuan, China}

\fntext[fund]{Supported by the Natural Science Foundation of Sichuan Province (Grant No. 2025ZNSFSC0077) and the National Natural Science Foundation of China (Grant No. 12371451).}

\begin{abstract}
Let $M^n$ be a closed minimal hypersurface in $\mathbb S^{n+1}$ with second fundamental form $A$. Let $J=\Delta+\abs{A}^2+n$ be the Jacobi operator and denote by $\lambda_1^J$ the first eigenvalue of $J$. Simons proved that $\lambda_1^J\leq-n$, with equality if and only if $M$ is totally geodesic. Moreover, if $M$ is not totally geodesic, then $\lambda_1^J\leq-2n$. Equality is attained by Clifford hypersurfaces. It is natural to ask whether there is a uniform gap below $-2n$. We prove that if $M$ is embedded and is neither totally geodesic nor a Clifford hypersurface, then $\lambda_1^J\leq-2n-\delta_n$ for some $\delta_n>0$ depending only on $n$. Examples of \^{O}tsuki show that embeddedness is essential, since $\lambda_1^J$ can approach $-2n$ from below for immersed hypersurfaces.
\end{abstract}


\end{frontmatter}

\section{Introduction}

Throughout this paper, all hypersurfaces are assumed to be smooth, connected and two-sided.

Let $M^n\to\mathbb S^{n+1}$ be a closed minimal immersion  with unit normal $\nu$ and second fundamental form $A$. The second variation of area in the direction $f\nu$ is $-\int_M fJf$, where
\begin{equation*}
J=\Delta+\abs{A}^2+n,\qquad \Delta=\diver\nabla.
\end{equation*}
Thus the least second variation under the constraint $\int_M f^2=1$ is the first eigenvalue $\lambda_1^J$ of $J$. By the Rayleigh characterization,
\begin{equation}\label{eq:rayleigh}
\lambda_1^J=\inf_{0\neq f\in C^\infty(M)}\frac{-\int_M fJf}{\int_M f^2}=\inf_{0\neq f\in H^1(M)}\frac{\int_M\zkh{\abs{\nabla f}^2-\kh{\abs{A}^2+n}f^2}}{\int_M f^2}.
\end{equation}
We write $\abs{M}$ for the $n$-dimensional area of $M$ and $\fint_M=\abs{M}^{-1}\int_M$.

Simons \cite[Lemma~6.1.7]{Sim68} proved that $\lambda_1^J=-n$ if and only if $M$ is totally geodesic and $\lambda_1^J\leq-2n$ otherwise. Wu \cite[Theorem]{Wu89} and Perdomo \cite[Theorem~2.3]{Per02} independently showed that $\lambda_1^J=-2n$ if and only if  $M$ is congruent to one of the Clifford hypersurfaces
\begin{equation}\label{eq:clifford}
C_k=\mathbb S^k\kh{\sqrt{\frac{k}{n}}}\times\mathbb S^{n-k}\kh{\sqrt{\frac{n-k}{n}}}\subset\mathbb S^{n+1},\qquad 1\le k\le n-1.
\end{equation}
In summary, for every closed immersed minimal hypersurface in $\mathbb S^{n+1}$, we have $\lambda_1^J\leq -n$. Moreover, if $\lambda_1^J<-n$, then $\lambda_1^J\leq -2n$. It is natural to ask whether there is a further gap below $-2n$. We give an affirmative answer to this question for embedded minimal hypersurfaces.

\begin{theorem}\label{thm:gap}
For every $n\geq2$, there exists a constant $\delta_n>0$ depending only on $n$ such that
\begin{equation}\label{eq:gap}
\lambda_1^J\leq-2n-\delta_n
\end{equation}
for every closed embedded minimal hypersurface $M^n\subset\mathbb S^{n+1}$ which is neither totally geodesic nor a Clifford hypersurface.
\end{theorem}

\begin{rem}
When $n=2$, the result follows from earlier work. A minimal two-sphere in $\mathbb S^3$ is totally geodesic \cite[proof of Corollary~3.3]{Per02}, and an embedded minimal torus is a Clifford torus by Brendle \cite[Theorem~1]{Brendle2013}. For an embedded minimal surface of genus $g\geq2$, Perdomo \cite[Remark~3.4]{Per02}, using the area estimate of Choi and Wang \cite[Corollary~5]{ChoWan83}, obtained
\begin{equation*}
-\lambda_1^J-4\geq\frac{g-1}{g+1}\geq\frac13.
\end{equation*}
Thus one may explicitly take $\delta_2=1/3$.
\end{rem}

Let $\delta_n$ be as in Theorem~\ref{thm:gap}. If $\abs{A}^2\leq n+\delta_n/2$, then \eqref{eq:rayleigh} gives
\begin{equation*}
\lambda_1^J\geq-n-\max_M\abs{A}^2\geq-2n-\frac{\delta_n}{2}>-2n-\delta_n.
\end{equation*}
Thus Theorem~\ref{thm:gap} yields the following corollary with $c(n)=\delta_n/2$.

\begin{cor}\label{cor:rigidity}
For every $n\geq2$, there exists a constant $c(n)>0$ such that any closed embedded minimal hypersurface $M^n\subset\mathbb S^{n+1}$ satisfying $\abs{A}^2\leq n+c(n)$ is either an equator or a Clifford hypersurface.
\end{cor}

Corollary~\ref{cor:rigidity} gives an affirmative answer to a question of Li and Zhao \cite[Problem~4.3]{LiZhao2026}.

Our proof of Theorem~\ref{thm:gap} relies on the following integral characterization of Clifford hypersurfaces.

\begin{theorem}\label{thm:averaged-rigidity}
For every $n\geq2$, there exists $\varepsilon_n>0$, depending only on $n$, such that a closed embedded minimal hypersurface $M^n\subset\mathbb S^{n+1}$ satisfying
\begin{equation}\label{eq:averaged-pinching}
\fint_M\zkh{\abs{\nabla A}^2+\kh{\abs{A}^2-n}^2}<\varepsilon_n
\end{equation}
is congruent to one of the Clifford hypersurfaces in \eqref{eq:clifford}.
\end{theorem}

\begin{rem}\label{rem:curvature}
After decreasing $\varepsilon_n$, one may omit the term $\abs{\nabla A}^2$ in \eqref{eq:averaged-pinching}. Indeed,  from Simons' identity \cite[(5.3.2)]{Sim68} that
\begin{equation*}
\fint_M\abs{\nabla A}^2=\fint_M \abs{A}^2\kh{\abs{A}^2-n}=\fint_M\kh{\abs{A}^2-n}^2+n\fint_M\kh{\abs{A}^2-n}\leq \fint_M\kh{\abs{A}^2-n}^2+n\kh{\fint_M\kh{\abs{A}^2-n}^2}^{1/2}.
\end{equation*}
Thus the left hand side of \eqref{eq:averaged-pinching} is at most $2\fint_M\kh{\abs{A}^2-n}^2+n\kh{\fint_M\kh{\abs{A}^2-n}^2}^{1/2}$.
\end{rem}

The following examples of \^{O}tsuki \cite[Theorem~5]{Otsuki1970} show that embeddedness is essential in Theorems~\ref{thm:gap} and~\ref{thm:averaged-rigidity} as well as in Corollary~\ref{cor:rigidity}.

\begin{prop}\label{prop:immersed}
For every $n\geq2$, there exists a sequence of closed minimal immersions $M_j^n\to\mathbb S^{n+1}$ with non-Clifford images such that
\begin{equation}\label{eq:immersed-limit}
\norm{\abs{A_j}^2-n}_{L^\infty(M_j)}\longrightarrow0,\qquad
\lambda_1^{J_j}<-2n,\qquad \lambda_1^{J_j}\longrightarrow-2n,
\end{equation}
where $J_j$ denotes the Jacobi operator of $M_j$.
\end{prop}

It is natural to ask how large $\delta_n$ can be in Theorem~\ref{thm:gap}. For the optimal constant, is equality in \eqref{eq:gap} attained? If so, which hypersurfaces realize equality?

In Section~\ref{sec:estimates}, we derive the spectral and algebraic estimates. In Section~\ref{sec:rigidity}, we prove Theorems~\ref{thm:averaged-rigidity} and~\ref{thm:gap}. Section~\ref{sec:immersed} is devoted to the proof of Proposition~\ref{prop:immersed}.

\section{Spectral and algebraic estimates}\label{sec:estimates}

Let $x:M^n\to\mathbb S^{n+1}$ be a minimal immersion with unit normal $\nu$ and second fundamental form $A$. We identify $A$ with the shape operator defined by $D_Y\nu=-AY$, where $D$ is the Euclidean connection. We use the Hilbert--Schmidt norm for tensors and matrices. Constants denoted by $c_n$ depend only on $n$ and may change between occurrences.

\begin{lem}\label{lem:spectral}
Let $M^n\to\mathbb S^{n+1}$ be a closed minimal immersion which is not totally geodesic. Set $\beta=-\lambda_1^J-2n\geq0$. Then
\begin{equation}\label{eq:gradient}
\int_M\abs{\nabla\abs{A}}^2\leq\frac n2\beta\int_M\abs{A}^2,\qquad
\int_M\abs{\nabla A}^2\leq\frac{n+2}{2}\beta\int_M\abs{A}^2.
\end{equation}
If $M$ is embedded and $0\leq\beta<1$, then
\begin{equation}\label{eq:average-curvature}
\frac{n^2\kh{1-\beta}}{n+\frac{n+2}{2}\beta}\leq\fint_M\abs{A}^2\leq n+\beta.
\end{equation}
If $M$ is embedded and $0\leq\beta\leq1/2$, then
\begin{equation}\label{eq:energy-beta}
\fint_M\zkh{\abs{\nabla A}^2+\kh{\abs{A}^2-n}^2}\leq K_n\beta,\qquad K_n=\frac{5n^2+7n+2}{2}.
\end{equation}
\end{lem}

\begin{proof}
The second inequality in \eqref{eq:gradient} is due to Wu \cite{Wu89}. We derive both inequalities directly. By Simons' identity \cite[(5.3.2)]{Sim68} and the refined Kato inequality \cite[(1.33)]{SchSimYau75}, we have
\begin{equation*}
\frac12\Delta\abs{A}^2=\abs{\nabla A}^2+\kh{n-\abs{A}^2}\abs{A}^2,\qquad
\abs{\nabla\abs{A}}^2\leq\frac n{n+2}\abs{\nabla A}^2\quad\text{a.e. on }M.
\end{equation*}
Since $\abs{A}$ is Lipschitz and not identically zero, we may take $f=\abs{A}$ in \eqref{eq:rayleigh}. Integrating Simons' identity and using the above inequalities, we obtain
\begin{equation*}
\begin{aligned}
\frac2n\int_M\abs{\nabla\abs{A}}^2\leq&\frac2{n+2}\int_M\abs{\nabla A}^2
\leq\int_M\kh{\abs{\nabla A}^2-\abs{\nabla\abs{A}}^2}\\
=&\int_M\kh{\abs{A}^4-n\abs{A}^2-\abs{\nabla\abs{A}}^2}
\leq\beta\int_M\abs{A}^2,
\end{aligned}
\end{equation*}
which proves \eqref{eq:gradient}.

Suppose that $M$ is embedded and $\beta<1$. Set $q=\fint_M\abs{A}^2$. Taking $f=1$ in \eqref{eq:rayleigh} gives $q\leq n+\beta$. By the estimate of Choi and Wang \cite[Corollary~3]{ChoWan83} and \eqref{eq:gradient},
\begin{equation*}
q-\kh{\fint_M\abs{A}}^2\leq\frac2n\fint_M\abs{\nabla\abs{A}}^2\leq\beta q.
\end{equation*}
On the other hand, since $\abs{\nabla\kh{\abs{A}^2}}^2\leq4\abs{A}^2\abs{\nabla A}^2$, we have for any $\eta>0$,
\begin{equation*}
\begin{aligned}
\Delta\sqrt{\abs{A}^2+\eta}
=&\frac{\abs{\nabla A}^2+\kh{n-\abs{A}^2}\abs{A}^2}{\sqrt{\abs{A}^2+\eta}}
-\frac{\abs{\nabla\kh{\abs{A}^2}}^2}{4\kh{\abs{A}^2+\eta}^{3/2}}\\
\geq&\frac{\kh{n-\abs{A}^2}\abs{A}^2}{\sqrt{\abs{A}^2+\eta}}.
\end{aligned}
\end{equation*}
Integrating over $M$ and letting $\eta\downarrow0$, we get $n\int_M\abs{A}\leq\int_M\abs{A}^3$ by dominated convergence. Hence, by the Cauchy--Schwarz inequality, Simons' identity and \eqref{eq:gradient},
\begin{equation*}
\begin{aligned}
n\sqrt{\kh{1-\beta}q}\leq& n\fint_M\abs{A}\leq\fint_M\abs{A}^3\leq\kh{q\fint_M\abs{A}^4}^{1/2}\\
=&\zkh{q\kh{nq+\fint_M\abs{\nabla A}^2}}^{1/2}\leq q\sqrt{n+\frac{n+2}{2}\beta}.
\end{aligned}
\end{equation*}
Since $q>0$, this proves \eqref{eq:average-curvature}. In particular, $n-q\leq\frac{3n+2}{2}\beta$. For $\beta\leq1/2$, we have
\begin{equation*}
\begin{aligned}
\fint_M\zkh{\abs{\nabla A}^2+\kh{\abs{A}^2-n}^2}=&2\fint_M\abs{\nabla A}^2+n(n-q)\\
\leq&\zkh{(n+2)\kh{n+\frac12}+\frac{n(3n+2)}2}\beta=K_n\beta.
\end{aligned}
\end{equation*}
\end{proof}

On a Clifford hypersurface the two principal curvatures $a$ and $b$ satisfy $ab=-1$. Hence $A^2-(a+b)A-I_{TM}=0$. Taking the inner product with $A$ gives $a+b=\tr A^3/n$. The next lemma estimates the error in this quadratic equation when $\abs{A}^2$ is allowed to vary.

\begin{lem}\label{lem:quadratic}
Let $M^n\to\mathbb S^{n+1}$ be a closed minimal immersion. Set
\begin{equation}\label{eq:tau-E}
\tau=\frac{2\tr A^3}{n+\abs{A}^2},\qquad E=A^2-\tau A-I_{TM}.
\end{equation}
Then
\begin{equation}\label{eq:E-estimate}
\int_M\abs{E}^2\leq c_n\int_M\kh{\abs{\nabla A}^2+\kh{\abs{A}^2-n}^2}.
\end{equation}
\end{lem}

\begin{proof}
Let $h_{ij}$ be the components of $A$ in an orthonormal frame and $\kappa_i$ its principal curvatures. Write $S=\abs{A}^2$ and $T_{ijkl}=h_{ij;kl}-h_{ij;lk}$, with the last index denoting the last differentiation. By the Gauss equation and the Ricci commutation formula \cite[(2.3), (2.5) and (3.6)]{ChengIshikawa1999}, $T$ is a sum of terms linear and cubic in $A$, and in a principal frame
\begin{equation*}
T_{ijij}=\kh{\kappa_i-\kappa_j}\kh{1+\kappa_i\kappa_j},\qquad\text{for all} \ i, j.
\end{equation*}
In particular, $\abs{T}\leq c_n(n+S)\abs{A}$ and $\abs{\nabla T}\leq c_n(n+S)\abs{\nabla A}$. Thus $\abs{\nabla\kh{T/(n+S)}}\leq c_n\abs{\nabla A}$. By antisymmetry and integration by parts,
\begin{equation*}
\int_M\frac{\abs{T}^2}{n+S}
=-2\int_M\sum_{i,j,k,l}h_{ij;k}\kh{\frac{T_{ijkl}}{n+S}}_{;l}
\leq c_n\int_M\abs{\nabla A}^2.
\end{equation*}
Since $\tr A=0$, contracting the principal frame identity with $\kappa_j$ gives
\begin{equation*}
(n+S)E_{ii}=2\sum_j T_{ijij}\kappa_j+(n-S)\kh{\kappa_i^2-1}.
\end{equation*}
As $\abs{A^2-I_{TM}}\leq S+\sqrt n$, it follows that
\begin{equation*}
\abs{E}\leq\frac{2\sqrt S}{n+S}\abs{T}+\abs{S-n}.
\end{equation*}
Squaring and integrating proves \eqref{eq:E-estimate}.
\end{proof}

To compare the shape operators at different points of $M$, we extend them to the same Euclidean space $\R^{n+2}$. For a tangent endomorphism, a hat denotes extension by zero on $\operatorname{span}\dkh{x,\nu}$. Define
\begin{equation}\label{eq:B-definition}
B=\widehat A-x\otimes\nu-\nu\otimes x+\tau\nu\otimes\nu,
\end{equation}
where $\kh{a\otimes b}z=a\ip{b}{z}$. The choice of the last term makes $B$ constant on each Clifford hypersurface, as the following lemma shows.

\begin{lem}\label{lem:ambient-matrix}
Under the hypotheses of Lemma~\ref{lem:quadratic}, the matrix field $B$ satisfies
\begin{equation}\label{eq:B-algebra}
Bx=-\nu,\qquad B^2-\kh{\tr B}B-I_{\R^{n+2}}=\widehat E,\qquad \abs{B}^2\leq5\abs{A}^2+2.
\end{equation}
Moreover,
\begin{equation*}
\int_M\abs{DB}^2\leq c_n\int_M\kh{\abs{\nabla A}^2+\kh{\abs{A}^2-n}^2}.
\end{equation*}
\end{lem}

\begin{proof}
The restriction of $B$ to $TM$ is $A$ and its matrix on $\operatorname{span}\dkh{x,\nu}$ is $\left(\begin{smallmatrix}0&-1\\-1&\tau\end{smallmatrix}\right)$. Thus $\tr B=\tau$ and \eqref{eq:B-algebra} follows from $\abs{\tau}\leq2\abs{A}$. Differentiating \eqref{eq:B-definition} along a tangent vector $Y$ and using the Gauss formula, we obtain
\begin{equation*}
D_YB=\widehat{\nabla_YA}+\nu\otimes\kh{EY}+\kh{EY}\otimes\nu+\kh{Y\tau}\nu\otimes\nu.
\end{equation*}
Consequently, $\abs{DB}^2=\abs{\nabla A}^2+2\abs{E}^2+\abs{\nabla\tau}^2$. Note that $\abs{\nabla\tau}\leq10\abs{\nabla A}$ by \eqref{eq:tau-E}. Integrating over $M$ and using Lemma~\ref{lem:quadratic}, we get the desired estimate.
\end{proof}

\section{Averaged rigidity and the spectral gap}\label{sec:rigidity}

\begin{proof}[Proof of Theorem~\ref{thm:averaged-rigidity}]
Suppose the conclusion is not true. Then for some $n\geq2$, there exist closed embedded minimal hypersurfaces $M_j^n\subset\mathbb S^{n+1}$, none of which is a Clifford hypersurface, such that
\begin{equation*}
\fint_{M_j}\zkh{\abs{\nabla A_j}^2+\kh{\abs{A_j}^2-n}^2}\longrightarrow0.
\end{equation*}
Denote by $\Omega_j$ one of the two domains bounded by $M_j$ and by $\nu_j$ the outward unit normal of $\Omega_j$ along $M_j$. Define $B_j$ by \eqref{eq:B-definition} with respect to $\nu_j$ and put $\overline B_j=\fint_{M_j}B_j$. By \eqref{eq:B-algebra}, $\abs{\overline B_j}^2\leq5\fint_{M_j}\abs{A_j}^2+2=5n+2+o(1)$. Hence we may assume, by passing to a subsequence, that $\overline B_j$ converges to a symmetric matrix $B_\infty$.

By Lemmas~\ref{lem:quadratic} and \ref{lem:ambient-matrix} and the estimate of Choi and Wang \cite[Corollary~3]{ChoWan83} applied to each entry of $B_j$, we have
\begin{equation*}
\fint_{M_j}\abs{E_j}^2\longrightarrow0,\qquad
\fint_{M_j}\abs{B_j-\overline B_j}^2\leq\frac2n\fint_{M_j}\abs{DB_j}^2\longrightarrow0.
\end{equation*}
Consequently, $\fint_{M_j}\abs{B_j-B_\infty}^2\to0$. Averaging the second equality in \eqref{eq:B-algebra} over $M_j$ and applying the Cauchy--Schwarz inequality, we obtain, on letting $j\to\infty$,
\begin{equation}\label{eq:constant-polynomial}
B_\infty^2-\kh{\tr B_\infty}B_\infty-I_{\R^{n+2}}=0.
\end{equation}

Let $a>0>b$ be the roots of $t^2-\kh{\tr B_\infty}t-1=0$. Denote by $r$ and $s$ the dimensions of $\ker\kh{B_\infty-aI}$ and $\ker\kh{B_\infty-bI}$, respectively. By \eqref{eq:constant-polynomial}, we have
\begin{equation*}
r+s=n+2,\qquad ra+sb=\tr B_\infty=a+b,\qquad ab=-1.
\end{equation*}
Hence $(r-1)a=-(s-1)b$, which implies $r,s\geq2$. Let $r=k+1$. Then $a=\sqrt{(n-k)/k}$ and $b=-1/a$. Choose orthonormal coordinates such that $B_\infty x=(au,bv)$ for $x=(u,v)\in\R^{k+1}\times\R^{n-k+1}$. On $\mathbb S^{n+1}$, set
\begin{equation*}
f(x)=\ip{B_\infty x}{x}=a\abs{u}^2+b\abs{v}^2,\qquad
X(x)=\frac12\nabla^{\mathbb S^{n+1}}f=B_\infty x-f(x)x.
\end{equation*}
Note that $f(x)=(a-b)\kh{\abs{u}^2-k/n}$. Thus $C=\set{f=0}$ is just $C_k$ in \eqref{eq:clifford}. Since $\abs{X}^2=\ip{B_\infty^2x}{x}=1$ on $C$ by \eqref{eq:constant-polynomial}, $-X$ is the outward unit normal of $\Omega_C=\set{f>0}$.

We next use the outward normals to obtain an upper bound for $\abs{M_j}$. Since $B_jx=-\nu_j$ and $X+\nu_j$ is orthogonal to $x$, we have
\begin{equation}\label{eq:oriented-average}
\fint_{M_j}\kh{\abs{\nu_j+X}^2+f^2}
=\fint_{M_j}\abs{\kh{B_\infty-B_j}x}^2\longrightarrow0.
\end{equation}
In particular, $\fint_{M_j}\ip{X}{\nu_j}\to-1$. The divergence theorem on the sphere gives, for all large $j$,
\begin{equation*}
\frac12\abs{M_j}\leq-\int_{M_j}\ip{X}{\nu_j}
=-\int_{\Omega_j}\diver X\leq\int_{\mathbb S^{n+1}}\abs{\diver X}.
\end{equation*}
Hence $\int_{M_j}\kh{\abs{\nu_j+X}^2+f^2}\to0$. For every $p\in M_j$ and $0<r<\pi/2$, the monotonicity formula of Choe and Gulliver \cite[Theorem~3]{ChoeGulliver1992} gives
\begin{equation*}
\abs{M_j\cap B_r(p)}\geq\int_{M_j\cap B_r(p)}\cos d(p,x)\geq\omega_n\sin^n r,
\end{equation*}
where $d$ is spherical distance and $\omega_n$ is the volume of the Euclidean unit $n$-ball. In particular, $\inf_j\abs{M_j}>0$.

We claim that $\max_{M_j}\abs{f}\to0$. Otherwise, passing to a subsequence, we can find $p_j\in M_j$ with $\abs{f(p_j)}\geq2\varepsilon$ for some $\varepsilon>0$. By uniform continuity, $\abs{f}\geq\varepsilon$ in $B_r(p_j)$ for some $0<r<\pi/2$ independent of $j$. Consequently,
\begin{equation*}
\int_{M_j}f^2\geq\varepsilon^2\abs{M_j\cap B_r(p_j)}\geq\varepsilon^2\omega_n\sin^n r,
\end{equation*}
which contradicts $\int_{M_j}f^2\to0$.

Put $t_j=\max_{M_j}\abs{f}$. For large $j$, the sets $\set{f>t_j}$ and $\set{f<-t_j}$ are connected. Indeed, they admit deformation retractions onto $\mathbb S^k\times\set{0}$ and $\set{0}\times\mathbb S^{n-k}$, respectively. Neither set meets $\partial\Omega_j=M_j$. Hence $\chi_{\Omega_j}$ is constant on each set. Passing to a subsequence, we may assume that these constants are $c_+,c_-\in\set{0,1}$, respectively, independent of $j$. Since $t_j\to0$ and $C$ has measure zero, we have
\begin{equation*}
\chi_{\Omega_j}\longrightarrow c_-+(c_+-c_-)\chi_{\Omega_C}\qquad\text{a.e. on }\mathbb S^{n+1}.
\end{equation*}
For any smooth function $\phi$ on $\mathbb S^{n+1}$, the area bound and \eqref{eq:oriented-average} imply
\begin{equation*}
\abs{\int_{M_j}\phi\kh{1+\ip{X}{\nu_j}}}
\leq\norm{\phi}_{L^\infty}\abs{M_j}^{1/2}\kh{\int_{M_j}\abs{X+\nu_j}^2}^{1/2}\longrightarrow0.
\end{equation*}
By the divergence theorem and dominated convergence,
\begin{equation*}
\begin{aligned}
\int_{M_j}\phi=&-\int_{M_j}\phi\ip{X}{\nu_j}+o(1)
=-\int_{\Omega_j}\diver(\phi X)+o(1)\\
\longrightarrow&-(c_+-c_-)\int_{\Omega_C}\diver(\phi X)
=(c_+-c_-)\int_C\phi.
\end{aligned}
\end{equation*}
Since $\inf_j\abs{M_j}>0$, taking $\phi=1$ gives $c_+-c_-=1$. By uniform approximation, the area measures converge weakly to the area measure of $C$ with multiplicity one.

Since $\max_{M_j}\abs{f}\to0$ and the limiting measure has support $C$, we also have $M_j\to C$ in Hausdorff distance. White's theorem \cite[Theorem~5.1]{White2016} gives smooth convergence with multiplicity one. In particular, for large $j$ each $M_j$ is a normal graph over $C$ whose graph function tends to zero in $C^{2,\alpha}$, $0<\alpha<1$. By the local rigidity theorem of Al\'ias and Piccione \cite[Theorem and Remark~4.5]{AliasPiccione2013}, they are congruent to members of the Clifford family. The only minimal member has radius $\sqrt{k/n}$ in the first factor, contradicting the choice of $M_j$.
\end{proof}

\begin{proof}[Proof of Theorem~\ref{thm:gap}]
Suppose $M$ is neither totally geodesic nor a Clifford hypersurface. If $\beta=-\lambda_1^J-2n<1/2$, then by Theorem~\ref{thm:averaged-rigidity} and Lemma~\ref{lem:spectral},
\begin{equation*}
\varepsilon_n\leq\fint_M\zkh{\abs{\nabla A}^2+\kh{\abs{A}^2-n}^2}\leq K_n\beta.
\end{equation*}
Thus \eqref{eq:gap} holds with $\delta_n=\min\dkh{1/2,\varepsilon_n/K_n}$.
\end{proof}

\section{Immersed examples}\label{sec:immersed}

\begin{proof}[Proof of Proposition~\ref{prop:immersed}]
For $0<a<1/\sqrt n$, denote by $h(\theta,a)$ the nonconstant support function with minimum $a$ in \^{O}tsuki's construction \cite[(4.24)--(4.27) and Theorem~5]{Otsuki1970} and by $\Theta(a)$ its least period. It follows from \cite[\S~0, (0.5) for $n=2$, and Main Theorem for $n\geq3$]{Otsuki1974} that $\Theta$ is continuous and
\begin{equation*}
\Theta(a)<\sqrt2\,\pi,\qquad \lim_{a\uparrow1/\sqrt n}\Theta(a)=\sqrt2\,\pi.
\end{equation*}
By the intermediate value theorem, we can choose $a_j\uparrow1/\sqrt n$ such that $\Theta(a_j)/(2\pi)$ is rational for each $j$. The corresponding immersions close up on $\mathbb S^{n-1}\times\mathbb S^1$ and are two-sided by orientability.

Write $h_j=h(\cdot,a_j)$ and $b_j=\max h_j$. By \cite[(4.24)--(4.26) and Remark~2]{Otsuki1970},
\begin{equation*}
a_j^2\kh{1-a_j^2}^{n-1}=b_j^2\kh{1-b_j^2}^{n-1},\qquad
\abs{A_j}^2=n(n-1)\frac{h_j^2}{1-h_j^2}.
\end{equation*}
Since $t(1-t)^{n-1}$ has a unique maximum at $1/n$ on $[0,1]$, we have $b_j\to1/\sqrt n$. Thus $\abs{A_j}^2$ is nonconstant and converges uniformly to $n$. In particular, the images are non-Clifford. By \eqref{eq:rayleigh} and the equality characterization \cite[Theorem~2.3]{Per02},
\begin{equation*}
-2n-\norm{\abs{A_j}^2-n}_{L^\infty(M_j)}\leq\lambda_1^{J_j}<-2n,
\end{equation*}
which proves \eqref{eq:immersed-limit}.
\end{proof}

\section*{Disclose of AI use}

We used OpenAI Codex (GPT-6) to search the literature, check the arguments and references, and assist with drafting, revising and typesetting the manuscript.The proofs use no computer calculations or formal verification software. No data or code are needed to verify the results. We take full responsibility for the manuscript.

\end{document}